\documentclass[11pt,a4paper,oneside,reqno]{amsart}
\usepackage[T1]{fontenc}
\usepackage{lmodern}
\usepackage{amssymb,mathtools}
\usepackage[expansion=false]{microtype}
\usepackage[width=162mm,height=245mm,headsep=6mm,footskip=12mm]{geometry}
\usepackage{xcolor}
\definecolor{inkblue}{RGB}{22,65,106}
\usepackage[colorlinks=true,allcolors=inkblue,bookmarksnumbered=true,
  pdftitle={Maximum q-ary codes with distances two and four},
  pdfsubject={Extremal combinatorics and coding theory}]{hyperref}

\newtheorem{theorem}{Theorem}[section]
\newtheorem{proposition}[theorem]{Proposition}
\newtheorem{lemma}[theorem]{Lemma}
\DeclareMathOperator{\supp}{supp}
\DeclareMathOperator{\wt}{wt}
\newcommand{\C}{\mathcal C}
\newcommand{\B}{\mathcal B}
\newcommand{\G}{\mathcal G}
\newcommand{\LL}{\mathcal L}
\newcommand{\F}{\mathcal F}
\newcommand{\R}{\mathbb R}
\newcommand{\ind}{\mathbf 1}
\newcommand{\zero}{\mathbf 0}
\newcommand{\arxiv}[1]{\href{https://arxiv.org/abs/#1}{arXiv:#1}}
\newcommand{\doi}[1]{\href{https://doi.org/#1}{doi:#1}}
\newcommand{\casehead}[1]{\par\smallskip\noindent\textit{#1.}\enspace}
\title[Maximum codes with distances two and four]
  {Maximum $q$-ary codes with distances two and four}
\author{Kun Wang}
\address{Center for Mathematics and Physics, Beijing Institute of Technology, Zhuhai, China}
\email{kunwang@bitzh.edu.cn}
\date{December 28, 2026}
\begin{document}
\begin{abstract}
How many words of length $n$ over $q$ symbols can have all their
pairwise Hamming distances in $\{2,4\}$? We give an elementary
solution for every $q$ and $n$, without computer search.
For $q\ge5$ and $n\ge4$ the maximum is
$\max\{q^2,q(n-2),1+\binom n2\}$.
We classify all maximum codes in this range up to equivalence.
\end{abstract}
\maketitle

\section{The problem and the results}
Let $\Sigma$ be an alphabet of $q\ge2$ symbols, including $0$
and $1$. A \emph{$q$-ary code} of length $n\ge1$ is a set
$\C\subseteq\Sigma^n$. Its elements are words $x=(x_1,\dots,x_n)$,
also called \emph{codewords}. The \emph{Hamming distance} $d(x,y)$
counts the positions in which $x$ and $y$ differ. More precisely,
writing $[m]=\{1,\ldots,m\}$ for $m\ge1$, we call
$\Delta(x,y)=\{i\in[n]:x_i\ne y_i\}$ the \emph{difference set}
of $x,y$. Thus $d(x,y)=|\Delta(x,y)|$.

We seek the largest size $A_q(n)$ of a code satisfying
\[
      d(x,y)\in\{2,4\}\qquad(x,y\in\C,\ x\ne y).
\]
We allow either distance to be absent and do not assume linearity.
Unless stated otherwise, every code considered below satisfies
this distance condition. We call such a code $\C$ \emph{maximum}
if $|\C|=A_q(n)$.

\subsection*{Three constructions}
For $n\ge4$ we have three ways to build large codes. The first uses
two letters as parameters, the second a letter and a position,
and the third is built from the pairs of positions in $[n]$.

We call words over $\{0,1\}$ \emph{binary}. Write $0^k$ for a
string of $k$ zeros, with $0^0$ the empty string, and $\zero$ for
the zero word when its length is clear. For $S\subseteq[m]$ the
\emph{indicator word} $\ind_S\in\{0,1\}^m$ is given by
\[
  (\ind_S)_j=
  \begin{cases}
    1,&j\in S,\\
    0,&j\notin S,
  \end{cases}
  \qquad j\in[m].
\]
In particular, $e_i=\ind_{\{i\}}$ is the $i$th \emph{unit word}.
For an arbitrary word $x$, the set of its nonzero positions is its
\emph{support} $\supp(x)=\Delta(x,\zero)$, and the size of this set
is its \emph{weight} $\wt(x)$. Thus $\ind_S$ has support $S$ and
weight $|S|$.

In the following constructions we concatenate the entries of
each tuple and take $e_i$ to have length $n-2$.
\begin{align*}
 \G   &=\{(a,a,b,b,0^{n-4}):a,b\in\Sigma\},\\
 \LL  &=\{(a,a,e_i):a\in\Sigma,\ i\in[n-2]\},\\
 \B   &=\{\zero\}\cup\{\ind_S:S\subseteq[n],\ |S|=2\}.
\end{align*}
In $\G$ and $\LL$, changing one parameter changes two entries,
and changing both changes four. In $\B$, every nonzero word has
weight two. Two distinct pairs give words at distance two if
they meet and four if they are disjoint.
The three sizes are $q^2$, $L=q(n-2)$ and $B=1+\binom n2$,
respectively.

Two codes are \emph{equivalent} if one can be obtained from the
other by permuting coordinates and independently permuting the
symbols in each coordinate. We call these operations
\emph{relabeling}. A code is \emph{essentially binary} if each
coordinate uses at most two symbols, or equivalently, if it can
be relabeled as a binary code.

For fixed $q$ these sizes are constant, linear and quadratic in
$n$, respectively. When $q\ge5$, each construction is optimal
for some range of lengths, and together they account for every
maximum code of length at least four.

\begin{theorem}\label{main}
For $q\ge5$ and $n\ge4$,
\[
                    A_q(n)=\max\{q^2,L,B\}.
\]
Up to equivalence the complete list of maximum codes is
\[
\begin{array}{c|cccc}
 n& 4\le n<q+2 & n=q+2 & q+2<n\le2q-2 & n\ge2q-1\\ \hline
 \text{Maximum codes}&\G & \G,\LL & \LL & \B
\end{array}
\]
\end{theorem}

For $q\ge5$ and $n=q+2$, the codes $\G$ and $\LL$ have the
same distance matrix after a suitable ordering of their words.
Indeed, for any bijection
$b\mapsto i$ from $\Sigma$ to $[n-2]$, the map
$(a,a,b,b,0^{n-4})\mapsto(a,a,e_i)$ preserves all distances.
Yet only four coordinates vary in $\G$ and all $n$ vary in $\LL$,
so the two codes are inequivalent.

For the three smaller alphabets, $\B$ is already maximum at
length six. At length seven we also obtain a sharp bound for
codes over at most four symbols that are not essentially binary.
\begin{theorem}\label{other}
For $q\ge2$ the first three values are
\[
 A_q(1)=1,\qquad A_q(2)=q,\qquad A_q(3)=\max\{q,4\}.
\]
For $2\le q\le4$ the remaining values are
\[
\begin{array}{c|ccc}
 q& n=4& n=5 & n\ge6\\ \hline
 2&8&16&B\\
 3&9&16&B\\
 4&16&16&B
\end{array}
\]
For these three alphabets $\B$ is the unique maximum code up to
equivalence for $n\ge7$. At length seven, any code over at most
four symbols that is not essentially binary has at most $20$ words.
The four-symbol code $\LL$ attains this bound.
\end{theorem}

\subsection*{Previous work}
Boyvalenkov et al.~\cite[Conjecture~1(i)]{BDZZ} conjectured that
$A_q(n)=B$ for $q\in\{2,3,4\}$ and $n\ge6$.
For $q=2$ the bound follows from Barg and Musin~\cite[Theorem~11]{BM}
and was proved directly by Landjev and Rousseva~\cite{LR}.
Barg et al.~\cite{BGKLTY} obtained the same binary maximum even
when the two distances may be chosen freely. Lin, Djaljapayan and
Yu~\cite{LDY} settled the conjecture for $q=3,4$, using computer
verification for $6\le n\le15$. For these two alphabets we give
a proof without computer search and establish uniqueness for
$n\ge7$ in Section~\ref{smallq}.

There is also a short route from the binary problem to a classical
diameter theorem. Since all codewords have the same weight parity,
the first $n-1$ bits determine the last. Deleting it gives a family
of the same size in which no distance exceeds four. For $n\ge6$,
Kleitman's theorem~\cite{Kl} gives the bound $1+(n-1)+\binom{n-1}{2}=B$.
For $n\ge7$ equality forces the image to be a ball of radius
two~\cite{Bez,Fr}. Moving its center to zero and restoring the
last bit to give even weight recovers $\B$ up to equivalence.
For the distances $\{2,4,\ldots,2t\}$, Dong
et al.~\cite{DGL} determined the binary maximum for
$n\ge2t+2$. Zhu and Tian~\cite[Theorem~2.3]{ZT} used the same
projection to prove uniqueness for $n\ge2t+3$.

For $q\ge5$ the construction $\LL$ of Djaljapayan, Lin and
Yu~\cite{DLY} delays the point at which $\B$ becomes maximum.
Let $N_*(q)$ be the least $N$ such that $A_q(n)=B$ for all
$n\ge N$. At $n=2q-2$ we still have $L-B=q-4>0$, so
$N_*(q)\ge2q-1$. Djaljapayan, Lin and Yu also obtained upper bounds
for all $q\ge5$, in particular $N_*(q)\le2q+1$ for $q\ge26$.
For general alphabets the result of Zhu and
Tian~\cite[Theorem~5.9]{ZT} at $t=2$ gives uniqueness of $\B$ for
$n\ge4+256q^2$.

We build on the analysis in~\cite{DLY} of how overlapping supports
constrain the symbols on them. Theorem~\ref{main} shows that the
lower bound $N_*(q)\ge2q-1$ is sharp for every $q\ge5$ and that $\B$
is unique from this length on. It also classifies the maximum
codes at every shorter length down to four.

\subsection*{Three words distinguish the constructions}
In proving Theorem~\ref{main} we first take $q\ge5$ and
$n\ge q+2$, counting all coordinates, including constant ones.
At $n=q+2$ we have $q^2=L>B$. Once we prove the upper bound
$q^2$ at this length, it holds for shorter codes too, since we
can append zeros to every word without changing any distance.
The construction $\G$ attains this bound down to length four.

The tie at $n=q+2$ also suggests what to look for in the proof.
The distance matrix alone cannot distinguish $\G$ from $\LL$.
To tell them apart, it suffices to look at triples of words
and keep track of \emph{where} they differ.

Call a coordinate \emph{active} in a family of words if at least
two symbols occur there, and \emph{constant} otherwise. For a triple
$x,y,z$ the number of active coordinates is
$v(x,y,z)=|\Delta(x,y)\cup\Delta(x,z)|$. At a coordinate with
two distinct symbols, two of the three pairs disagree. With three
symbols, all three pairs disagree. Consequently
\begin{equation}\label{triple}
  2v(x,y,z)\le d(x,y)+d(y,z)+d(z,x)\le12.
\end{equation}
Now take three words at mutual distance four in each construction.
In $\G$ let both $a$ and $b$ take three distinct values. In $\LL$
choose three distinct letters and three distinct positions for
the unit words. In $\B$ take three disjoint pairs. The distances
are the same in all three examples, yet the triples have four,
five and six active coordinates, respectively. These are the
largest possible values of $v$ in the three codes. Only four
coordinates vary in $\G$, a triple in $\LL$ uses at most three
positions beyond the first two, and $\B$ attains the bound
in \eqref{triple}.

Suppose first that every triple has $v\le5$. Once we fix two words
at distance four, a third word can depart from their common symbols
in at most one further position. Grouping words by that position
leads to the bound $L$ and identifies the equality cases. If no
pair is at distance four, a simpler count suffices
(Sections~\ref{five} and~\ref{small}).

If some triple has $v=6$, equality in \eqref{triple} forces exactly
two symbols in each of its active coordinates. In every coordinate
there is now a \emph{majority symbol}, the one used at least twice.
Taking these symbols as zeros turns the three words, after
relabeling, into the indicators of three disjoint pairs. In
Sections~\ref{six} and~\ref{endmain} we use these three words to
bound the whole code by $B$.

\section{Local facts}
We often choose a codeword $x$ as the origin, so that distances
from $x$ become weights. To \emph{send $x$ to zero}, we permute
the symbols at each position $i$ so that $x_i$ becomes $0$, using
the same permutation at that position for every word. This preserves
all pairwise distances. We say that a word $w$ is \emph{supported
in} $S$ if $\supp(w)\subseteq S$.

For $x\in\Sigma^m$ and $J\subseteq[m]$, the \emph{projection}
$x|_J=(x_j)_{j\in J}$ retains the indicated positions in increasing
order. Deleting a coordinate preserves distances within any family
on which that coordinate is constant. We will often fix a symbol
in one position, collect all words with that symbol there, and
delete the position. The resulting family is a \emph{slice}.

A family has \emph{mutual distance} $r$ if every two distinct
members are at distance $r$. A \emph{line} is a family whose words
agree outside two specified positions and in which any two
distinct words differ in both of those positions.
Up to equivalence it has the form $\{(a,a,0,\ldots,0):a\in T\}$
for $T\subseteq\Sigma$. The line is \emph{full} if $T=\Sigma$.

\begin{lemma}\label{local}
The following bounds hold for codes with the stated distances.
\begin{enumerate}
\item Words on a fixed support of size two form a line of size at
most $q-1$. Distinct such supports meeting at a point force
agreement there. If $n\ge q$, there are at most $\binom n2$ words
of weight two. For $n>q$, equality forces every pair to occur once,
with a consistent nonzero symbol at each coordinate.
\item In length three or four over $b$ symbols, a family at mutual
distance two has size at most $\max\{b,4\}$. If it has more than
four words it is a line. In length four a code allowing both distances
has size at most $b\max\{b,4\}$.
\item In arbitrary length, a family at mutual distance two has size
at most $\max\{4,q,n\}$. If its size exceeds four it is a line or
is equivalent to a family of distinct unit words. In that case its
size is at most $\max\{q,n\}$.
\end{enumerate}
\end{lemma}
\begin{proof}
Represent each word of weight two by an edge on $[n]$ joining
its two nonzero positions. Words on the same edge differ at both
ends. Words on distinct edges sharing a vertex must
agree there, since otherwise their distance would be three. It
follows that a repeated edge meets no other distinct edge.

At a vertex incident with a repeated edge the degree, counted
with multiplicity, is therefore at most $q-1$. At every other
vertex it is at most $n-1$. Summing degrees counts each word twice
and proves (1). When $n>q$, a repeated edge makes the inequality
strict.

For (3), we may assume there are at least two words, all at
mutual distance two. Send one word to zero.
The remaining edges are pairwise intersecting. If there is only
one distinct edge, the code is a line. If there are several, none
repeats. Either all edges share a vertex (a \emph{star}), or they
form a triangle. Indeed an edge missing the common point of two
edges must join their other endpoints. In a star, swap the common nonzero
symbol at the center with zero and relabel the leaves. This gives
unit words, including the image of the original zero. A triangle
gives four words including zero. This proves (3). In length three or
four there are at most four distinct unit words, giving the first
two assertions in (2). Fixing the last symbol in length four leaves
a family at mutual distance two in length three, proving the last
assertion.
\end{proof}

\begin{lemma}\label{shell}
Let $p,p'$ be words of length three differing in every position.
A family at mutual distance two whose words are also at distance
two from both $p$ and $p'$ has at most two members.
\end{lemma}
\begin{proof}
Relabel so that $p=000$ and $p'=111$. Each word must agree
with each of $p,p'$ exactly once, so it is a permutation of
$(0,1,a)$ with $a\notin\{0,1\}$. Replace $a$ by $*$ and color
each pattern by the cyclic order of its marks ($01*$ or $0*1$).
Two words at distance two agree in one position and cannot have
identical patterns. The other two marks are therefore interchanged,
so the two words have opposite colors. Each color occurs at most once.
\end{proof}

\begin{lemma}\label{four}
For $q\ge5$, a code with at most four active coordinates has size
at most $q^2$, with equality only for $\G$ up to equivalence.
\end{lemma}
\begin{proof}
Delete the constant coordinates and pad to length four if necessary.
Each of the $q$ slices at the last position has size at most $q$
by Lemma~\ref{local}(2). For equality every slice must be a full
line. In fact, a single full line forces the entire code to lie
in $\G$ after relabeling.

Relabel so that this line consists of the words $(a,a,0,0)$
for $a\in\Sigma$. Given any word $(x,y,u,v)$, first compare it
with a line word for which $a\notin\{x,y\}$. The first two
positions contribute two, so $(u,v)$ has even weight. Now take
$a=x$. The first two positions must still contribute an even
number, whence $x=y$.

It follows that distinct final pairs are at even distance and
hence differ in both positions. They define a bijection between
the sets of letters used in these two positions. Extending it to
a permutation of $\Sigma$ lets us relabel the final pairs as
$(b,b)$. The code is now contained in $\G$, and equality of sizes
gives the result.
\end{proof}

\section{Exactly five active positions}\label{five}

For $q\ge5$, four active positions suffice for $q^2$ words.
Requiring exactly five active positions lowers the maximum.
We need this strict inequality to classify the codes of size
$q^2$ at $n=q+2$.

\begin{lemma}\label{fivelemma}
If $q\ge5$ and exactly five positions are active, then $|\C|<q^2$.
\end{lemma}
\begin{proof}
Delete the constant coordinates. We keep track of the pairs of
positions on which words at distance two differ. In the
\emph{distance-two graph} the vertices are the words, and we
join $x$ to $y$ when $d(x,y)=2$, labeling the edge by $\Delta(x,y)$.

Each edge restricts the choice of symbols throughout the code.
To see this, relabel its endpoints as $00000$ and $11000$. The
first two entries of any word must then both belong to $\{0,1\}$
or both lie outside it. Otherwise its distances to the endpoints
would have opposite parity.

We first look for two incident edges whose labels meet in one
position, then for two with the same label. If neither occurs,
the graph has degree at most two at every vertex, and we can use
its components to bound the number of words.

\casehead{Two labels intersect in one position at a vertex}
By Lemma~\ref{local}(1) we may take the vertex and two such neighbors
to be $00000,11000,10100$. Applying the parity rule to both
edges shows that the first three symbols are either all in
$\{0,1\}$ or all outside it. Denote these two parts by $D$ and
$E$, respectively, and call the last two entries the \emph{tail}.

For each initial triple in $D$ the corresponding tails differ
in both positions. Thus there are at most $q$ tails for this
triple. More usefully, at most two of them can be at distance
one from a prescribed tail, since each entry can be matched
only once.

Suppose first that $E$ is empty. If the initial triples all have
the same weight parity, there are at most four choices of triple,
giving $|D|\le4q$. If both parities occur, fix any initial triple
and choose a word whose triple has the opposite parity. Each tail
of the fixed triple must be at distance one from the chosen tail.
This gives $|D|\le8\cdot2=16$.

Suppose now that $E$ is nonempty. A tail in $E$ has weight one
by comparison with zero. It is at distance one from every tail
in $D$, since the first three positions already contribute three.
Again $|D|\le16$. For a fixed tail in $E$ the initial triples use only
$q-2$ symbols. Lemma~\ref{local}(2) gives at most
$\max\{q-2,4\}\le q-1$ such triples.
If just one tail occurs in $E$, this gives $|\C|\le16+q-1<q^2$.

Suppose that at least two tails occur in $E$. If all were of
the form $(c,0)$, every tail in $D$ would end in zero to be at
distance one from two of them. This would leave a constant
coordinate. By symmetry both forms $(c,0)$ and $(0,d)$ occur.

If there is just one tail of each form in $E$, tails in $D$ belong
to $\{(0,0),(c,d)\}$. Each allows at most four binary triples,
so $|\C|\le8+2(q-1)<q^2$. A third distinct tail rules out
$(c,d)$, leaving only $(0,0)$ in $D$ and hence $|D|\le4$.

In this last case split $E$ into $U,V$ according to the two
tail forms, with $|U|\ge|V|$. If $|U|\le q-1$, then
$|\C|\le4+2(q-1)$. Otherwise the size of $U$ restricts $V$.

Indeed, deleting the common zero in $U$ leaves four positions
over the $q-1$ nonzero symbols. Since $|U|>q-1\ge4$,
Lemma~\ref{local}(2) gives two words of $U$ at distance four.
Their initial triples differ everywhere. Each triple from $V$
is at distance zero or two from both, since the tails contribute
two. Equality with either triple would give distance three from
the other, so both distances are two. Lemma~\ref{shell} now gives
at most two words for each of the $q-1$ possible tails in $V$.
In $U$ the first symbol has $q-2$ choices, each leaving at most
$q-1$ words by Lemma~\ref{local}(2). Combining these bounds with
$|D|\le4$ gives
\[
 |\C|\le4+(q-2)(q-1)+2(q-1)=q^2-q+4<q^2.
\]

\casehead{A repeated label at a vertex}
We may now assume that distinct labels at any vertex are disjoint.
Two incident edges with the same label give three words on a line.
Choose a longest line and, after relabeling, write its words as
$(a,a,000)$ for $a\in K$, where $|K|=k\ge3$. We call the first
two entries the \emph{prefix} and the last three the tail.

As in the proof of Lemma~\ref{four}, for any word we can choose
$a\in K$ avoiding both letters of its prefix. Its tail must have
weight zero or two. No line word can therefore match just one
letter of the prefix. The prefix is either $(a,a)$ for some
$a\in K$ or a pair of symbols outside $K$.
A word with zero tail already lies on the line by maximality.

Fix a prefix $(a,a)$ with $a\in K$. All nonzero tails with this
prefix have the same support, since two different pairs would
intersect and give intersecting labels at $(a,a,000)$. Suppose
two such tails occur. They differ at both positions of their
common pair.
Every prefix in $\C$ is at distance zero or two from $(a,a)$.
Thus a tail anywhere in $\C$ on another pair would have to agree
with both tails at the intersection to keep both distances even.
This is impossible. All nonzero tails in $\C$ would therefore use
the same pair, leaving a constant coordinate. Hence the $k$ prefixes
contribute at most $2k$ words.

For the remaining words there are $q-k$ choices of the first
symbol and three choices of the tail support. Fixing both leaves
at most three positions free, so all distances in the group are
two. Any two distinct labels at a vertex would intersect in these
three positions. Thus each group lies on a line and has size at
most $k$. We obtain
\[
 |\C|\le2k+3(q-k)k\le(3q+2)^2/12<q^2\qquad(q\ge5).
\]

\casehead{All labels at each vertex are disjoint}
With no repeated label, the graph has maximum degree at most
two, since five positions accommodate only two disjoint pairs.
Any two neighbors of a vertex differ in four positions, excluding
triangles. Each connected component is thus a path (possibly a
single vertex) or a cycle of length at least four.

To bound the number of vertices we compare two estimates for
the rank of a matrix, one coming from the five coordinates and
the other from the paths and cycles.

Put $N=|\C|$. The \emph{adjacency matrix} $A$ has $A_{xy}=1$
for adjacent vertices and $0$ otherwise, and $I$ denotes the
identity matrix. In $\R^\Sigma$ write $\mathbf u_a$ for the unit vector
at $a$ and $\mathbf 1$ for the all-ones vector. We represent the symbols by
the vectors $\mathbf u_a-q^{-1}\mathbf 1$, whose coordinates sum
to zero. For a word $x$ put
$\phi(x)=(\mathbf u_{x_i}-q^{-1}\mathbf 1)_{i=1}^5$.
The \emph{Gram matrix} of these vectors is
\[
 \bigl(\langle\phi(x),\phi(y)\rangle\bigr)_{x,y\in\C}
   =\bigl(5-d(x,y)-5/q\bigr)_{x,y\in\C}
   =4I+2A+(1-5/q)J,
\]
where $J$ is the all-ones matrix. Each of the
five blocks has coordinate sum zero, so the rank is at most $5(q-1)$.

For $z=(z_x)_{x\in\C}$ real, with $\mathsf T$ denoting transpose,
\[
 z^{\mathsf T}(2I+A)z=
 \sum_{xy\ \mathrm{edge}}(z_x+z_y)^2+
 \sum_{x\in\C}(2-\deg x)z_x^2.
\]
Each edge is counted once. For $(2I+A)z=0$, the sum of squares
forces opposite values at the ends of every edge and zero at
vertices of degree less than two. Hence $z$ vanishes on paths
and on odd cycles. On each even cycle we may freely alternate
$c$ and $-c$, giving one dimension of the kernel. Since an even
cycle uses at least four vertices and $J$ has rank one,
\[
   3N/4\le\operatorname{rank}(2I+A)\le5(q-1)+1.
\]
This gives $N<q^2$ for $q\ge6$.

For $q=5$ the rank estimate alone falls short, but it tells us
what to look for. The $J$ term vanishes, so if $N\ge25$, at least
$N-20$ components are even cycles. They cannot all have length
at least six, since $6(N-20)>N$. Thus there is a four-cycle.
After relabeling, its words are
\[
 00000,\quad11000,\quad11110,\quad00110 .
\]
Indeed the two neighbors of zero have disjoint supports. The opposite word is at
distance four from zero and two from each neighbor, so contains
both supports with their symbols. The four vertices already have
degree two, so all remaining
words are at distance four from each of them.

Every remaining word thus agrees with each cycle vertex in
exactly one position. We use these agreements to divide the
remaining words into seven groups, each with two entries fixed.
No such group can have three words, since they would form a
triangle.

If the last entry is zero, the first four avoid $0,1$. Fixing the
first entry gives three groups. If the last entry is nonzero,
consider the pairs of positions $\{1,2\}$ and $\{3,4\}$. Changing
one pair from $00$ to $11$ on the cycle preserves the number of
agreements. Thus each pair contains equally many zeros and ones.
Exactly one pair reads $01$ or $10$, and the other avoids both
symbols. Choosing the pair and its order gives four more groups.
Counting the four cycle vertices and at most two words in each
of the seven groups gives the contradiction
\[
                25\le N\le4+3\cdot2+4\cdot2=18.\qedhere
\]
\end{proof}

\section{No triple varies in six coordinates}\label{small}

Even if each triple has at most five active coordinates, all $n$
may be active in the code. In $\LL$, group the words by the position
of the one among the last $n-2$ entries. Within each group, only
the first two coordinates vary, and they vary together. We shall
recover this common pair in the equality case with more than five
active coordinates.

\begin{proposition}\label{few}
Let $q\ge5$, $n\ge q+2$, and suppose $v\le5$ for every triple.
Then $|\C|\le L$. Equality is possible only for $\LL$, or for
$\G$ when $n=q+2$, up to equivalence.
\end{proposition}

\begin{proof}
With at most five active coordinates, Lemmas~\ref{four}
and~\ref{fivelemma} give $|\C|\le q^2\le L$, with equality
throughout only for $\G$ at $n=q+2$.

Suppose then that $s+4$ coordinates are active, where
$2\le s\le n-4$. We may choose two words at distance four,
since otherwise Lemma~\ref{local}(3) gives $|\C|<L$. Relabel
them as $(0000,\zero)$ and $(1111,\zero)$. We call the first
four coordinates the \emph{core} and write $J=[4]$. These four
coordinates are already active in any triple containing our two
words. Since $v\le5$, every word has at most one nonzero entry
outside the core.

This partitions the code into an internal part, consisting of
words supported in $J$, and $s$ nonempty groups, one for each
active outside position. Within each part the projection
$\pi(w)=w|_J$ is injective, since two words with the same
projection would be at distance at most one. We can therefore
work with four-letter words, provided we remember which part
each came from.

Write $\mathcal I$ for the projected internal part, which contains
$x=0000$ and $y=1111$. Denote the projected groups by $U,V,\ldots$,
keeping their outside positions as labels even if the sets of
projections coincide. For $p$ in a specified part, let $\widehat p$
be its unique original word.

The outside positions contribute two differences between groups
and one between a group and $\mathcal I$. Thus on the core
\[
\begin{array}{ll}
  d(p,u)\in\{0,2\}&\text{for projections in different groups},\\
  d(p,z)\in\{1,3\}&\text{for a group projection and }z\in \mathcal I.
\end{array}
\]
For unequal projections $p,u$ from different groups we call
$\Delta(p,u)$ a \emph{difference pair}. The question is whether
all such comparisons pick out the same pair.

\casehead{Fixing one projection}
Fix $p$ in a group $V$. To control its difference pairs with
all other groups at once, choose a word $z\in\mathcal I$ at
distance three from $p$ on the core. Such a choice is always
possible, since $p$ cannot be at distance one from both $x$
and $y$. Put $T_p(z)=\Delta(p,z)$. For $u$ in another group
we have
\[
 v(\widehat p,\widehat u,\widehat z)
   =2+|\Delta(p,z)\cup\Delta(p,u)|\le5.
\]
The two outside positions leave only three active positions in
the core, all used by $\Delta(p,z)$. Thus
\begin{equation}\label{fixedp}
 \Delta(p,u)\subseteq T_p(z)
 \qquad\text{for every $u$ in a group other than $V$.}
\end{equation}
For fixed $p$ this holds for \emph{every} eligible $z$. We
will use this freedom when several difference pairs occur.

We count words by their difference sets from $p$. In $\mathcal I$ there
are four possible singletons and four possible triples. Each
singleton gives at most one word, each triple at most $q-1$
by Lemma~\ref{local}(2), since every varying position avoids
the corresponding letter of $p$. Thus $|\mathcal I|\le4+4(q-1)=4q$.

For a group $U\ne V$, \eqref{fixedp} leaves at most three possible
pairs. For each pair only its two positions and the outside
position of $U$ vary. Each avoids one symbol, so again there are
at most $q-1$ words. Allowing for $p$ itself gives
\begin{equation}\label{onegroup}
                         |U|\le1+3(q-1).
\end{equation}
If there are no difference pairs, comparison across groups
shows that all group projections coincide. Then
$|\C|\le4q+s\le4q+n-4<L$, with a gap of at least
$q^2-5q+2>0$.

\casehead{A common pair $R$}
Suppose $R$ is the only difference pair. All group projections
agree off $R$, even within a single group by comparison with
another group. Choose two original words realizing $R$. They
already differ on $R$ and at their two outside positions.
An internal word can therefore depart from the common symbols
on the two remaining core positions in at most one place.

Relabel these two common symbols as zero. Now every word, internal
or otherwise, has at most one nonzero entry outside $R$. We have
reduced the core from four positions to two, leaving $s+2$ active
positions outside it.

There are at most two words supported in $R$. Indeed, such a word
must be at distance one on $R$ from both projections realizing the
pair. If these are $(a,b)$ and $(a',b')$, only $(a,b')$ and
$(a',b)$ qualify.
Regroup the other words by their single nonzero position outside
$R$. Each group varies in at most three positions and so has size
at most $q$ by Lemma~\ref{local}(2). Projection onto $R$ is again
injective within groups. Across groups two projections are equal
or differ in both places.

Suppose two projections in a group differ in one position,
say $(a,b),(a',b)$ with $a\ne a'$. Every other group must avoid
$a,a'$ in the first position and $b$ in the second. Its outside
entry also avoids zero. Lemma~\ref{local}(2) now gives
\[
           |\C|\le 2+q+(s+1)(q-1)<q(s+2)\le L.
\]
We may thus assume that any two distinct group projections
differ in both places. As in Lemma~\ref{four}, a single relabeling
makes them all diagonal pairs $(a,a)$. If at most two such pairs
occur, then $|\C|\le2+2(s+2)<L$. If at least three occur, no word
can be supported in $R$, since a pair cannot be at distance one
from three diagonal pairs. Hence $|\C|\le q(s+2)\le L$.

For equality all coordinates must be active and every group must
use the entire diagonal.
Within a group the outside symbol is then constant, since a
change there would give distance three. Relabeling that symbol
as one in each outside position gives $\LL$.

\casehead{Several difference pairs}
We first show that two distinct difference pairs can be seen
from a single projection $p$. Form a graph on the labeled
projections $(V,p)$, $p\in V$. Join unequal projections in
different groups and label the edge by their difference pair.

If no vertex sees two labels, every component with edges has
a single label. Fix an edge $(V,p)(U,u)$. A vertex in another
component must avoid adjacency to both ends, so it can only be
$(V,u)$ or $(U,p)$. Even an edge between these two vertices
has the original label, a contradiction. Thus some $(V,p)$ is
incident with two distinct labels $R_1,R_2$.

For this $p$, every $T_p(z)$ contains both $R_1$ and $R_2$
by \eqref{fixedp}. Two distinct pairs in a triple exhaust it,
so $T_p(z)=R_1\cup R_2$ for every eligible $z$. Only one of
the four triples in the count of $\mathcal I$ remains, giving
\[
                         |\mathcal I|\le 4+(q-1)=q+3.
\]
Let $u_1,u_2$ be projections with $\Delta(p,u_i)=R_i$ for $i=1,2$,
each from a group other than $V$. They must belong to a single
group $U$. Otherwise the three original words would vary in
three outside and three core coordinates.

If there is a third group $W$, take $w\in W$. For each $i=1,2$,
the triple $\widehat p,\widehat u_i,\widehat w$ already varies in
three outside positions and on $R_i$. Hence
$\Delta(p,w)\subseteq R_1\cap R_2$. Since this intersection is a
singleton and $d(p,w)$ is even, $w=p$. Thus $W=\{p\}$.
Interchanging $V$ and $W$ gives $V=\{p\}$ as well.
For $s\ge3$, applying \eqref{onegroup} to $U$ gives
\[
          |\C|\le(q+3)+1+3(q-1)+(s-1)=4q+s<L.
\]

\casehead{Exactly two groups and several difference pairs}
For $s=2$ we have no third group to compare with $U$ and $V$.
Instead we use both internal words $0000$ and $1111$ to show that
$\min\{|U|,|V|\}\le2$. The distances to these two words are odd
on the core, so each projection has an odd number of zeros and
an odd number of ones. Up to reordering, the possibilities are
\[
                1000,\qquad 0111,\qquad 01ab
        \quad(a,b\notin\{0,1\}).
\]
Two projections from different groups must agree at a zero and
at a one. This is immediate if they coincide. Otherwise the two
outside positions and the two core positions where the projections
differ are already active. Of the two remaining positions, at
least one must stay constant when we add $\widehat x$ to the
pair, and hence must be zero. Adding $\widehat y$ instead forces
a common one.

If both groups contain the third form, its unique zero and one
must occupy the same positions in both, forcing these positions
on every projection. This would leave only one difference pair.
Hence one group uses only the two binary forms. If it has at least
three projections, two have the same form. By swapping zero and
one we may take them to have a single one in different positions.
Every projection in the opposite group must have ones in both
positions. It therefore has just one zero, with at most two choices
for its position. This proves the claim. Fixing a projection in the
smaller group and applying \eqref{onegroup} to the larger gives
\[
             |\C|\le(q+3)+2+1+3(q-1)=4q+3<q^2.\qedhere
\]
\end{proof}

\section{A triple varying in six coordinates}\label{six}

Suppose now that $q\ge5$, $n\ge q+2$ and some triple has $v=6$.
Equality in \eqref{triple} tells us both that all three distances
are four and that each active position uses just two symbols.
Send the majority symbol in each position to zero and the minority
symbol, when present, to one. At each of the six active positions
exactly one word now has a one. The three supports are therefore
disjoint, and their sizes have pairwise sums four. Each has size
two. We call these pairs $P_1,P_2,P_3$ the \emph{blocks}.

The three words are now the indicators $\ind_{P_i}$, just as
in $\B$. To see how far the rest of the code can depart from
$\B$, we compare each word with these three indicators. Since we
chose the origin by taking coordinatewise majorities, it need
not be a codeword. Thus we cannot assume at the outset that all
nonzero words have weight two or four.

Write $t=q-2$ for the number of \emph{extra symbols}, those outside
$\{0,1\}$, and $r=n-6$ for the number of \emph{outside coordinates},
those beyond the blocks. Thus $t\ge3$ and $r\ge t-2\ge1$.

\subsection*{The possible words}
For two words with supports $S,T$, their distance counts the
positions in the symmetric difference $(S\setminus T)\cup(T\setminus S)$
together with the disagreements on the \emph{overlap} $S\cap T$.
For a word $w$ of weight $k$, let $a_i$ count its nonzero entries
in $P_i$ and $b_i$ count those that are extra symbols. On comparing
$w$ with $\ind_{P_i}$, precisely these $b_i$ entries disagree on
the overlap. Thus
\begin{equation}\label{major}
       d(w,\ind_{P_i})=k+2-2a_i+b_i\in\{0,2,4\}.
\end{equation}
The parity of \eqref{major} gives $b_i\equiv k\pmod 2$ in
every block. An odd weight therefore requires an extra symbol
in each of the three blocks. The upper bound of four forces
the support to meet every block for $k\ge3$ and to contain all
three blocks for $k\ge5$. In the latter case \eqref{major}
allows only $k=6$ with all $b_i=0$.

We say that a word \emph{fills} a block if both entries there
are nonzero. At weight four, for instance, the support either
meets each block once and extends outside, or fills one block
and meets each of the others once. Within the blocks, extra
symbols can occur only on a filled block at this weight. The table lists all
possibilities. The middle column names the corresponding families
in $\C$ ($i\in[3]$), and unspecified entries are zero.
\[
\begin{array}{ccl}
\text{Weight}&\text{Family}&\text{Nonzero entries}\\ \hline
0,6& &\text{none, or six ones on the blocks}\\
2&K&\text{a pair, with every entry inside the blocks equal to }1\\
2&C_i&\text{two extra symbols on }P_i\\
3&H&\text{one extra symbol in each block}\\
4&X&\text{one }1\text{ in each block and one outside entry}\\
4&D_i&11\text{ on }P_i\text{ and a single }1\text{ in each other block}\\
4&T_i&\text{two extra symbols on }P_i\text{ and a single }1\text{ in each other block}
\end{array}
\]
In $K$, one or both positions may be outside the blocks.
Write $D=\bigcup_{i=1}^3 D_i$.

If all weights are at most two, Lemma~\ref{local}(1) gives
$|\C|\le B$, with equality only for $\B$ up to equivalence since
$n>q$. From now on, fix a word of weight greater than two.

Its presence lets us count words of $K$ just by counting their
supports. Indeed, a repeated support in $K$ would lie entirely
outside the blocks, since the symbols inside the blocks are fixed.
The support of our chosen word would have to meet it to stay within
distance four. The word would therefore belong to $X$ and meet the
support once. At the common position it would have to agree with
both words on the repeated support, although these differ at both
positions.

\subsection*{What a marked block excludes}
Even a single word with extra symbols in both positions of $P_i$
rules out many pairs in $K$. We call such a block \emph{marked},
so $P_i$ is marked exactly when $C_i\cup T_i\ne\varnothing$.
Let $b$ count the marked blocks and $Z=\sum_{i=1}^3(|C_i|+|T_i|)$
count the words that mark them.

The symmetric difference of two even-sized supports has even
size. Two even-weight words must therefore disagree an even
number of times on their overlap. A word of $K$ meeting a marked
block $P_i$ just once would have exactly one such disagreement
with a word of $C_i$ or $T_i$. This excludes all such pairs from
$K$. For the same reason $X$ and every $D_j$ with $j\ne i$ are
empty.

A word of $C_i$ and one of $T_j$ with $i\ne j$ would be at
distance five. Thus with at least two marked blocks, either
all $C_i$ are empty or all $T_i$ are empty.

To count the words in $T_i$, label the two positions in
each block by the bits $0,1$. For a word in $D_i$ or $T_i$, its
\emph{pattern} records, in block order, which position carries the
one in each of the other two blocks. Two patterns are
\emph{complementary} if they differ in every bit.

Each pattern in $T_i$ contributes at most $t$ words, since the
extra symbols must differ in both places. Likewise $|C_i|\le t$.
Words of $T_i$ and $T_j$ with $i\ne j$ already differ in four
positions on $P_i\cup P_j$, so they agree on the third block.
This fixes one bit of each pattern when two of the families $T_i$
are nonempty, and both bits when all three are nonempty. Thus in
these cases each family allows at most two patterns and at most
one pattern, respectively.

\subsection*{The words of weight three}
For a word of $H$ the three positions of its support give a
three-bit pattern, one bit per block. We view these patterns as
vertices of the cube $\{0,1\}^3$, adjacent when they differ in
one bit. A pattern's parity is its number of ones modulo two.
Only one pattern from each complementary pair can occur, since
complementary supports give distance six. This leaves at most
four patterns. The next bound uses the restrictions on symbols
where the supports meet.

\begin{lemma}\label{hbound}
One pattern contributes at most $\max\{t,4\}\le t+1$ words.
In total $|H|\le2t+2$.
\end{lemma}
\begin{proof}
One pattern gives a family at mutual distance two in length three,
so Lemma~\ref{local}(2) settles the case of at most two patterns.
For three or four patterns we use two observations. Patterns
differing in two bits have supports that already differ in four
positions, forcing agreement at the shared position. Adjacent
patterns share two positions and require agreement in both or
in neither.

If three patterns have the same bit parity, each has two entries
fixed by the other two, so each occurs once. A fourth contributes at
most $t+1$, giving at most $t+4\le2t+2$ words in all.

Suppose there are two patterns of each parity. Patterns of
opposite parity must be adjacent, since they cannot be complementary.
Thus the four patterns form a square. All four supports share
one position, and each diagonal fixes the symbol there for its
two ends.
On an edge, if the two fixed symbols agree, agreement in the
other shared position follows, giving one word at each end.
Otherwise the sets of symbols in that other position are disjoint,
and each symbol occurs only once at its end. Thus an edge gives at
most $t$ words. Two opposite edges give at most $2t$.

There remain three patterns of mixed parity. They form a path,
and the endpoints share a fixed entry. Each endpoint therefore
contributes at most $t$ words. If one contributes just one word,
the total is at most $1+t+(t+1)$. Otherwise no middle word can
match the fixed entry, since that would fix a second entry at
each endpoint. In the other position shared with each endpoint,
the middle and that endpoint must therefore use disjoint sets
of symbols.

Let $a_1,a_2$ count the symbols used by the middle pattern in
these two positions. The endpoints contribute at most
$(t-a_1)+(t-a_2)$ words. The middle contributes at most $a_1+a_2$.
Indeed, if one count is one, the other position distinguishes
the middle words. If both counts are at least two, a violation
would require more than four words, hence a line by
Lemma~\ref{local}(2). A line varies in at least one of the two
positions, which then distinguishes all its words. Adding the
three bounds gives $2t$.
\end{proof}

\subsection*{When weight three occurs}
A single word of $H$ restricts every other family in the table.
Fix such a word and write $S$ for its support. It excludes both
zero and the word of six ones, at distances three and six.
For a word of $K$, $D$ or $X$, every overlap with $S$ is a
disagreement. If the overlap has size $j$, the distance is $5-j$
for $K$ and $7-j$ for $D$ or $X$. Hence a pair in $K$ must meet
$S$ exactly once, whereas a support in $D$ or $X$ must contain
all of $S$.

We count the pairs first. A pair in $K$ that meets a marked
block must equal that block. Otherwise we choose one of the $3-b$
unmarked positions in $S$ and one of the $3-b+r$ available
positions off $S$. This gives $|K|\le b+(3-b)^2+(3-b)r$.

A support in $D$ or $X$ extends $S$ by one position. Thus
$|D|\le3$ and $|X|\le r$, since two words of $X$ with the same
support could differ only in the outside entry. If a second
support occurs in $H$, every extension has to contain the union
of the two supports. This leaves no word in $X$ and at most one
in $D$.

For each marked block $|C_i|\le t-1$, since agreement on
$P_i\cap S$ would give distance three from our fixed word. For a word
of $T_i$, let $j$ count its ones on $S$. Set $\epsilon=1$ for
agreement at the unique point of $P_i\cap S$ and $0$ otherwise.
Its distance to the fixed word
is $6-j-\epsilon$, forcing $j+\epsilon=2$. Thus the four patterns,
in order of decreasing $j$, contribute at most
\[
                          t-1,\quad 1,\quad 1,\quad 0.
\]
For $j=2$ the symbol on $P_i\cap S$ must avoid one value.
For $j=1$ it is prescribed, and $j=0$ is impossible.

If $P_i$ is the only marked block, then
$Z\le(t-1)+(t-1)+2=2t$. Every word in $D$ must fill $P_i$
and have support $S\cup P_i$, so $|D|\le1$.

If $b\ge2$, then $D=X=\varnothing$ and the two types of marks
cannot coexist. Each $C_i$ contributes at most $t-1$ words.
For $b=2$, each $T_i$ allows at most two patterns, hence at most
$(t-1)+1=t$ words. For $b=3$, it allows at most one pattern,
giving at most $t-1$ words. Combining these counts with
Lemma~\ref{hbound} gives the following bounds.
\[
\begin{array}{l|cccc|l}
 & |K| & Z & |D|+|X| & |H| & |\C|\\ \hline
 b=0,\ \text{one pattern in }H &9+3r&0&3+r&t+1&13+4r+t\\
 b=0,\ \text{several patterns} &9+3r&0&1&2t+2&12+3r+2t\\
 b=1 &5+2r&2t&1&2t+2&8+2r+4t\\
 b=2 &3+r&2t&0&2t+2&5+r+4t\\
 b=3 &3&3(t-1)&0&2t+2&5t+2
\end{array}
\]

\subsection*{When weight three is absent}
With $H$ empty, every extra symbol in the six block positions
lies in a marked block.

If $b\ge2$, the pattern bounds give $Z\le4t$, and $D$ and $X$
are empty. Every pair in $K$ must meet the support of our word
of weight four or six. Apart from the three original pairs, it
can only join the one possible unmarked block to an outside
position. Thus $|K|\le3+2r$. Allowing also for weights zero
and six gives at most $5+2r+4t$ words.

Suppose $b=1$, with marked block $P_i$. Then $D_i\cup T_i$ is
nonempty. Otherwise $C_i$ is nonempty and the only possible word
of weight greater than two has ones on all six block positions.
It is at distance six from every word of $C_i$, a contradiction.

Let $a\ge1$ count the patterns in $D_i\cup T_i$.
A pattern contributes at most one word of $D_i$ and $t$ of $T_i$.
Complementary patterns already differ in all four positions of
the other two blocks. If both occur, every word on either pattern
must therefore have the same entries on $P_i$. Each pattern then
occurs just once. Pairing complementary patterns gives
$|D_i|+|T_i|\le2(t+1)$.
Within the six positions, $K$ has the original three pairs and
at most $4-a$ pairs joining the two unmarked blocks. Each pattern
excludes the pair specified by its complement.
Fix a word realizing one of the patterns. A pair meeting the outside
must contain one of its two single ones, giving at most $2r$ more. Hence
\[
 |\C|\le 2+3+(4-a)+2r+t+2(t+1)\le10+2r+3t.
\]

Finally suppose $b=0$. Since $H$ is empty, all six block
positions are binary. It remains to check that a given outside
position cannot carry two distinct nonzero symbols.

Only words of $X$ and $K$ can use such a position. Two words of
$X$ using it have even distance on the six block positions, hence
agree at the outside position. Two words of $K$ agree there by
Lemma~\ref{local}(1). A word of $K$ and a word of $X$ sharing
an outside position have respectively one and three nonzero
entries elsewhere. Those remaining entries are binary or, if
the other $K$ entry is outside, their supports are disjoint. In
both cases the remaining distance is even, forcing agreement at
the shared position. Thus the code is equivalent to a binary code.

\subsection*{Comparison with the binary construction}
Suppose $\C$ is not essentially binary and contains a word
of weight greater than two. The larger of the bounds in the
first and third rows of the table dominates all our estimates.
In terms of $n$ and $q$ this gives
\begin{equation}\label{sixbound}
  |\C|\le\max\{4n+q-13,\ 2n+4q-12\}
       \le6n-20=B-\frac{(n-6)(n-7)}2 .
\end{equation}
The two terms are $13+4r+t$ and $8+2r+4t$.
The second row of the table is bounded by the first term for
$r\ge t-1$ and by the second for $r=t-2$. The other comparisons
follow from $3\le t\le r+2$. For the second inequality, subtract
each term from $6n-20$. Since $n\ge q+2$ and $q\ge5$, we get
\[
  2n-q-7\ge0 \qquad\text{and}\qquad 4(n-q-2)\ge0.
\]

\section{The binary bound and the equality cases}\label{endmain}

To finish the proof of Theorem~\ref{main} we need the binary
bound, including its equality case. We give a direct proof that
obtains both from the same matrix identity.

Choose a codeword as the origin and compare the code with $\B$.
Each new word of weight four rules out every pair disjoint from
its support. To prove the bound we need to show that we lose at
least as many pairs as we gain words. The difficulty is that
several words may rule out the same pair.

\begin{lemma}\label{binary}
For $n\ge7$ a binary code with the prescribed distances has size
at most $B$, with equality only for $\B$ up to equivalence.
\end{lemma}
\begin{proof}
Send a word to zero. Set $k=n-4\ge3$ and let
$\F=\{[n]\setminus\supp(w):w\in\C,\ \wt(w)=4\}$.
Let $E$ consist of the pairs contained in at least one $F\in\F$.
A word of weight two on a pair in $E$ would be at distance six from
a word of weight four. Hence
\begin{equation}\label{loss}
                   |\C|\le B-|E|+|\F|.
\end{equation}
Taking complements has turned disjointness into containment,
so we can count the excluded pairs by studying intersections.
For $F,G\in\F$ write $j=|F\cap G|$. The corresponding words are
at distance $2(k-j)$, so $j=k-1$ or $k-2$ for $F\ne G$.
Thus any two members of $\F$ meet in at least $k-2$ points,
and the set $E$ of pairs they contain is called the
\emph{two-shadow} of $\F$.
The desired inequality $|\F|\le|E|$ is a case of Katona's
intersection shadow theorem~\cite{Ka}. See~\cite{AAK} for equality
and~\cite{FrM} for the rank method.

Let $W$ be the \emph{incidence matrix} with rows $F\in\F$ and
columns $e\in E$. Its entry $W_{F,e}$ is $1$ if $e\subseteq F$
and $0$ otherwise. It suffices to show that the rows are linearly
independent. For each $F$ we will assign weights to the pairs
so that their sum over the pairs of $G$ is one for $G=F$ and
zero for every other $G$.

For distinct $F,G$ there are only two possible values of $j$.
The quadratic
\[
     \tfrac12(j-k+1)(j-k+2)
       =\binom j2-(k-2)j+\binom{k-1}2
\]
has precisely the desired values. To express it as a sum over
the pairs $e$ of $G$, observe that exactly $\binom j2$ such
pairs lie in $F$. Also $\sum_{e\subseteq G,\,|e|=2}|e\cap F|=(k-1)j$,
since each of the $j$ common points lies in $k-1$ pairs of $G$.
There are $\binom k2$ pairs in all.

These counts give the weights
\[
 P_{F,e}=W_{F,e}-\frac{k-2}{k-1}|e\cap F|+\frac{k-2}{k}.
\]
Indeed, $(PW^{\mathsf T})_{F,G}$ sums these weights over the
pairs of $G$, giving exactly the quadratic above. Thus
$PW^{\mathsf T}=I$, proving $|\F|\le|E|$.

\casehead{What equality forces}
If $|\C|=B$, then \eqref{loss} and $|\F|\le|E|$ force both
$|\F|=|E|$ and the occurrence of every pair outside $E$.
If $\F$ is empty we have $\B$. Otherwise $P$ and $W^{\mathsf T}$
are square, so we can reverse the product. The change of order
is useful because the rows and columns of $W^{\mathsf T}P=I$
are now indexed by pairs. We can read off how often a given
pair occurs and how often two pairs occur together.

The diagonal of $W^{\mathsf T}P=I$ gives exactly $\lambda=\binom k2$
members containing each $e\in E$, since $P_{F,e}=1/\lambda$ for
$e\subseteq F$.
For adjacent pairs $e,f\in E$ (sharing one position), the off-diagonal
entry says the number $\mu$ of members containing both satisfies
\[
 2\mu-(k-2)(\lambda-\mu)=0,\qquad
 \mu=\binom{k-1}2.
\]
Indeed, for $F$ containing $e$, the entry $P_{F,f}$ is
$2/[k(k-1)]$ if $f\subseteq F$ and $-(k-2)/[k(k-1)]$ otherwise.

View $E$ as the edge set of a graph on $[n]$, writing $xy$ for
$\{x,y\}$. The crucial point is that $\mu>0$. Any two edges
$xy,xz$ lie together in some $F\in\F$, so $yz$ is also an edge.
Thus every component containing an edge is complete, meaning
that all its vertices are pairwise adjacent.

To find the size of such a component, fix an edge $xy$ and
count the choices of a member containing $xy$ and a third point
$z$ in it. Choosing the member first gives $(k-2)\lambda$
choices. Choosing $z$ first gives $\deg x-1$ possibilities,
each with $\mu$ choices of the member. Hence
$(\deg x-1)\mu=(k-2)\lambda$, so $\deg x=k+1$.
Any two members of $\F$ share at least $k-2\ge1$ points, so
only one component contains edges. It has $k+2$ vertices. Since
$|\F|=|E|=\binom{k+2}2=\binom{k+2}k$, all its $k$-subsets occur.

Let $R$ be the two points outside that component. The supports of
weight four are precisely the unions of $R$ with a pair in the
component. The weight-two supports are $R$ and all pairs crossing
from $R$ to the component. Flipping the two bits in $R$ exchanges
$R$ and the empty support, permutes the crossing pairs and turns
the weight-four supports into all pairs inside the component.
This gives $\B$.
\end{proof}

\begin{proof}[Proof of Theorem~\ref{main}]
Suppose $n\ge q+2$. If every triple has $v\le5$,
Proposition~\ref{few} gives $|\C|\le L$ and identifies the
equality cases.

Now suppose some triple has $v=6$. Take its majority symbols as
zeros, as in Section~\ref{six}. If $\C$ is not essentially binary
and contains a word of weight greater than two, \eqref{sixbound}
gives $|\C|\le6n-20$. For $n\ge8$ we have $6n-20<B$. At $n=7$
we have $q=5$ and $6n-20=B=22<L=25$. Thus no such code is maximum.

If all weights are at most two, every nonzero word has weight
two. Since $n>q$, Lemma~\ref{local}(1) gives $|\C|\le B$, with
equality only for $\B$ up to equivalence. For essentially binary
codes the same conclusion follows from Lemma~\ref{binary}.

Since $\LL$ and $\B$ attain the two bounds, $A_q(n)=\max\{L,B\}$.
Here $L\ge q^2$ with equality only at $n=q+2$. The difference
$B-L$ increases by $n-q$ from $n$ to $n+1$ and takes the values
$4-q$ and $2$ at $2q-2$ and $2q-1$. Thus the second transition has no tie.

It remains to recover the shorter lengths. For $4\le n<q+2$
append zeros to every word to obtain a code of length $q+2$.
This gives the bound $q^2$, attained by $\G$. If the original
code was maximum, the padded code is maximum as well. It has a
constant coordinate, whereas $\LL$ has none, so it must be
equivalent to $\G$. Under this equivalence the appended positions
go to constant positions of $\G$. Deleting them gives precisely
the shorter version of $\G$.
\end{proof}

\section{Short words and small alphabets}\label{smallq}
We turn to Theorem~\ref{other}. For $n<4$ the only possible
distance between distinct words is two. Thus $A_q(1)=1$.
At length two no symbol repeats in either position, so a maximum
code is a full line of size $q$. At length three,
Lemma~\ref{local}(3) gives $A_q(3)\le\max\{q,4\}$. The two
terms are attained by
\[
       \{(a,a,0):a\in\Sigma\}
       \qquad\text{and}\qquad P=\{000,110,101,011\}.
\]
The proof of the lemma also shows that these are the only
possible maximum codes up to equivalence. Both occur for $q=4$.

For the rest of this section $q\le4$ and $n\ge4$. For $n\ge9$
we can regard the code as a five-symbol code and apply
Theorem~\ref{main}. We begin with the shorter lengths, where the
size of the alphabet matters.

\subsection*{Length four}
For $q=2$ all weights have the same parity. Either parity class,
the words of even or of odd weight, gives eight words. For $q=4$,
$\G$ attains the bound of Lemma~\ref{local}(2).

For $q=3$ consider the three slices at the last position.
If each slice has size at most three,
the total is at most nine. Otherwise a slice of size four is $P$
after relabeling. Every triple in the other slices is at odd
distance from each member of $P$. Comparing with $000,110,101$
as in Lemma~\ref{fivelemma} leaves just the four binary triples
of odd weight and $222$. No triple can occur in two slices, so
there are at most $4+5=9$ words, attained by $\G$.

Suppose equality holds. If one slice has size four, the other
two must separate the odd binary triples from $222$, since these
two types cannot coexist in a slice. This gives all even-weight
binary words together with $2222$.

Otherwise all three slices have size three. Such a slice is a
line or can be relabeled as $000,110,101$. The latter comparison
again leaves just five projections for the other six words,
so a full line occurs. From this point the proof of
Lemma~\ref{four} gives $\G$, since $q\ge3$ suffices to choose
$a\notin\{x,y\}$. The two codes are inequivalent. In each coordinate
the three symbols occur $(4,4,1)$ times in one code and $(3,3,3)$
times in the other.

\subsection*{A linear space from distance parity}
At lengths six and seven, six is the only positive even distance
we must exclude. We first use the parity condition to show that,
after translating a codeword to zero, the code lies in a linear
space $D$ of just $64$ words. Each set of words in $D$ at mutual
distance six then contains at most one codeword.

With at most four symbols, two bits suffice to represent each
letter. Let $\mathbb F_2=\{0,1\}$ be the field with arithmetic
modulo two, and identify $\Sigma$ with a subset of $\mathbb F_2^2$
containing zero. We work in $V=(\mathbb F_2^2)^n$, with all
dimensions taken over $\mathbb F_2$. A \emph{translate} of
$S\subseteq V$ by $x\in V$ is the set $x+S=\{x+s:s\in S\}$.
Translation in $V$ preserves distances and the number of symbols
used in each position. Choosing $x\in\C$ and replacing $\C$ by
$x+\C$ therefore lets us assume $\zero\in\C$.

For a symbol $(a,b)$ the expression $a+b+ab$ equals one precisely
when the symbol is nonzero. Thus weight parity is given by
\[
     Q(w)=\sum_{i=1}^n(a_i+b_i+a_ib_i),
     \qquad w=((a_i,b_i))_{i=1}^n.
\]
This is a \emph{quadratic form} over $\mathbb F_2$ since $Q(0)=0$
and its \emph{polar form}
$\langle x,y\rangle=Q(x+y)+Q(x)+Q(y)$ is bilinear.
Indeed each coordinate contributes $ad+bc$ for symbols
$(a,b),(c,d)$. It is \emph{nondegenerate}, that is, only the zero vector
has zero pairing with every vector. For this pairing on the Klein
four-group $\mathbb F_2^2$ and the even-weight count below, see
H\"ohn~\cite{Hoehn}.

Two vectors are \emph{orthogonal} if their pairing is zero.
Since $Q(x+y)$ is the parity of $d(x,y)$ and zero is a codeword,
$Q$ vanishes on every codeword and the codewords are mutually
orthogonal. By bilinearity the pairing vanishes on their linear span,
so $Q$ is additive there and hence vanishes there as well.

Extend the span to a subspace $D$ maximal under inclusion with
$Q|_D=0$. Put $h=\dim D$ and
$D^\perp=\{x\in V:\langle x,u\rangle=0\text{ for all }u\in D\}$.
Then $D\subseteq D^\perp$ and $\dim D^\perp=2n-h$, so $h\le n$.
Each vector of $D^\perp\setminus D$ has $Q=1$, since otherwise
it could be adjoined to $D$.

To determine $h$ exactly, count the excess of even over odd
weights in $V$ in two ways. Counting by coordinates gives
$\sum_{x\in V}(-1)^{Q(x)}=(1-3)^n=(-2)^n$, since each coordinate
has one zero and three nonzero symbols.

Now partition $V$ into the distinct translates $x+D$, called
\emph{cosets} of $D$. For $x\notin D^\perp$ choose $u\in D$ with
$\langle x,u\rangle=1$. Translation by $u$ interchanges the two
signs on $x+D$, so the contribution from this coset is zero.
In $D^\perp$ the sign is positive precisely on $D$. Thus
\[
 (-2)^n=|D|-(|D^\perp|-|D|)=2^{h+1}-2^{2n-h}.
\]
Dividing by $2^h$ gives $2-2^{2(n-h)}=(-1)^n2^{n-h}$.
Thus $h=n$ for even $n$ and $h=n-1$ for odd $n$.
In particular $D=D^\perp$ for even $n$.

At length six, $D$ has $64$ words and $\B$ has
$16$ words. This suggests partitioning $D$ into groups of four
words at mutual distance six. It suffices to find just one such
group that is a \emph{plane}, a two-dimensional subspace, since
its translates then give the partition. A plane
$\{0,x,y,x+y\}$ works precisely when $x,y,x+y$ all have
\emph{full support}, meaning that none of their entries is zero.
We include a length-four variant for use at length seven.

\begin{lemma}\label{full}
Let $D=D^\perp$ in $(\mathbb F_2^2)^m$ with $m\ge1$. If every word has even weight, then
$D$ contains a two-dimensional subspace whose three nonzero members
have full support. The same conclusion holds for $m=4$ if $D$ has
no words of weight one and has a word of weight four, even without
the evenness hypothesis.
\end{lemma}
\begin{proof}
The key is that we can choose a basis separately at each position.
Once we have found a word of full support, a change of bases will
let us find a second word differing from it everywhere.

In each position choose any nonzero symbol to serve as the first
basis vector $(1,0)$. These changes preserve the pairing, since
distinct nonzero symbols pair to one. Collect the first bits into
$a\in\mathbb F_2^m$ and the second bits into $b\in\mathbb F_2^m$.
It would suffice to make every bit of $b$ equal to one.

To see which $b$ occur, put $K=\{a:(a,0)\in D\}$. For $(a,b)\in D$
and $u\in K$ we have
$\langle(a,b),(u,0)\rangle=b\cdot u=\sum_i b_i u_i=0$.
The possible $b$ therefore lie in the ordinary dot-product
orthogonal complement of $K$. Since $\dim D=m$ and the kernel
of projection onto $b$ has dimension $\dim K$, both spaces have
dimension $m-\dim K$ and hence coincide. Thus the all-ones vector
occurs as $b$ exactly when every vector of $K$ has even weight.

When every word of $D$ has even weight, this gives a full-support
word $x$. In the other case such a word is given. Now choose the
symbols of $x$ as the first basis vectors. In the length-four case
the new $K$ contains the all-ones vector. It cannot contain a word
of weight one or three, since either that word or its complement
would give a word of weight one in $D$. Thus in both cases we
can again make all the second bits one. The resulting word $y$
differs from both zero and $x$ in every position, so $x,y$ span
the desired plane.
\end{proof}

\subsection*{Lengths five and six}
At length six take the plane $W$ given by Lemma~\ref{full}.
Its cosets partition $D$ into $64/4=16$ sets of four words at
mutual distance six. Each contains at most one codeword, so
$|\C|\le16$, with equality for $\B$. Padding gives the same
bound at length five, attained by the even-weight binary code.

For $q=4$ and $n=4,5$ the dimension formula gives $|D|=16$.
A maximum code therefore fills a translate of $D$. Conversely,
every translate of a four-dimensional subspace on which
$Q$ vanishes works, since no even distance can exceed four. In length
five over at most three symbols, each coordinate projection of
that subspace has size at most two, since its size is a power of
two. This leaves exactly the even-weight binary code up to equivalence.

\subsection*{Length seven}
At length seven $D$ still has $64$ words, but $\B$ has $22$.
A partition into groups of four at mutual distance six would
give the bound $16$, so it cannot always exist.

If $\C$ has a constant coordinate, deleting it gives $|\C|\le16$
by the length-six bound. Otherwise, since $\zero\in\C\subseteq D$,
each coordinate projection of $D$ is a nonzero subspace of
$\mathbb F_2^2$. Call a position \emph{binary} if this projection
has dimension one, and label its two symbols $0,1$. In every other
position $D$ uses all four symbols. We distinguish cases according
to the number $\ell$ of binary positions.

When $\ell$ is small, the average weight is high, so many words
must have weight six. Set
$M_i=|\{w\in D:\wt(w)=i\}|$. By linearity the symbols used at
each position occur equally often. A binary position is therefore
nonzero in half the words and any other in three quarters. Counting
the nonzero entries by rows and by columns, and using
$M_2+M_4+M_6=63$, gives
\[
 2M_2+4M_4+6M_6=32\ell+48(7-\ell),\qquad
 M_6=42-8\ell+M_2.
\]

\casehead{At most two binary positions}
Join two words of $D$ when their distance is six. Each vertex
$x$ has $M_6\ge26$ neighbors, namely the words $x+w$ with
$\wt(w)=6$ in $D$. A triangle in this graph is enough to recover
the partition. Indeed, translate its vertices to $0,u,v$. Then
$u,v,u+v$ all have weight six, so every coset of
$\operatorname{span}_{\mathbb F_2}\{u,v\}$ consists of four words
at mutual distance six. As at length six, this gives $|\C|\le16$.

If the graph were bipartite, the larger of its two vertex classes
would give at least $32$ words at distances two or four. This
contradicts $A_5(7)=25$ by Theorem~\ref{main}, since a four-symbol
code is also a five-symbol code.

Thus the graph is not bipartite, and its minimum degree is at
least $26>2\cdot64/5$. It must contain a triangle by
Andr\'asfai, Erd\H{o}s and S\'os~\cite[Lemma~1.2]{AES}.
Their short argument runs as follows. Take a shortest odd cycle,
of length $g$. If $g\ge5$, no edge joins nonconsecutive vertices
on it, and each outside vertex has at most two neighbors on it.
Indeed, three or more neighbors would cut the cycle into arcs
of length at least two, including an odd arc of length at most
$g-4$. Closing this arc through the outside vertex would give
a shorter odd cycle. Each of the $64$ vertices thus has at most
two neighbors on the cycle. Summing degrees over the cycle gives
$26g\le2\cdot64$, a contradiction.

\casehead{At least three binary positions}
Here it is simpler to separate the binary positions from the
rest. Move them to the front, so each word has a binary
\emph{prefix} of length $\ell$ and a \emph{suffix} of length
$m=7-\ell\le4$. Let $R$ be the set of suffixes of $D$. Once a
suffix is fixed, the only restriction on the prefix in $D$ is
that its weight have the same parity as the weight of the suffix.

Indeed, every even binary vector supported on the first $\ell$
positions is orthogonal to $D$ and has $Q=0$, so belongs to $D$
by maximality. Adding these vectors to a word gives all prefixes
of the required parity. They are also precisely the kernel of
projection onto $R$, whence $\dim R=6-(\ell-1)=m$.

The binary positions contribute zero to the polar form. Thus
$R\subseteq R^\perp$, with equality by dimension. Moreover $R$
has no word of weight one. Such a word would force every symbol
at that position to be orthogonal to a fixed nonzero symbol,
although all four symbols occur there. In particular $m=1$ is
impossible.

If $m=4$, we can again produce four words at mutual distance
six, this time by combining distance four on the suffixes with
distance two on the prefixes. The mean weight in $R$ is
$4\cdot(3/4)=3$, so the presence of zero forces a word of
weight four. Lemma~\ref{full} gives a plane $W$ in $R$ whose
nonzero words all have weight four. Choose a linear bijection
$\phi$ from $W$ onto the even binary triples. The four words
$(\phi(w),w)$ form a subspace of $D$ at mutual distance $2+4=6$.
Its cosets give $|\C|\le16$.

If $m=3$, the possible nonzero weights in $R$ are two and three.
Both parities occur since the mean weight is $9/4$. Weight parity
on $R$ is additive by orthogonality, so each parity class has four
words. Words of different parities are at distance three, since
weight one is impossible.

Group $\C$ by its four-bit prefixes. Each prefix allows at most
four suffixes, since their parity is prescribed. Two prefixes at
distance three would require suffixes of opposite parity, giving
total distance six. Two complementary prefixes force identical
suffixes, so if both occur, each occurs just once.

In the latter case every other prefix must be at distance two
from both, since its distances from them sum to four and neither
can be three. The six possibilities form three complementary
pairs, contributing at most four words per pair. This gives
$|\C|\le2+3\cdot4$. If no complementary pair occurs, the prefixes
differ in at most two positions. Appending a parity bit to each
turns distances one and two into distance two. By
Lemma~\ref{local}(3), the resulting binary family of length five
has at most five members. Hence $|\C|\le5\cdot4=20$.

If $m=2$, $R$ consists of four suffixes at mutual distance two.
There are $16$ possible even binary prefixes of length five.
Reusing a prefix gains at most three words but rules out every
prefix at distance four from it. A codeword with such a prefix
would have to match two different suffixes to avoid distance six.

Let $S$ be the set of prefixes used with at least two suffixes
and write $s=|S|$. Let $N(S)$ consist of the even prefixes at
distance four from some member of $S$. No prefix in $N(S)$ occurs,
so in particular $S\cap N(S)=\varnothing$. Distinct members of
$S$ are at distance two, whence $s\le5$ by Lemma~\ref{local}(3).
Counting one word per available prefix and at most three more
per member of $S$ gives
\[
 |\C|\le16+3s-|N(S)|.
\]
If $s=0$ this gives $|\C|\le16$. Otherwise translate $S$ to
contain zero, which preserves $|N(S)|$. Zero excludes the five
weight-four prefixes. The other $s-1$ members of $S$ have weight
two. Each excludes the three pairs disjoint from its support.
Any two of these supports meet in one point, so exactly one pair
is disjoint from both. Subtracting the pairwise overlaps gives
a lower bound even if a pair is excluded more than twice. Thus
\[
 |N(S)|\ge5+3(s-1)-\binom{s-1}{2},
 \qquad
 |\C|\le14+\binom{s-1}{2}\le20.
\]

More than $20$ words therefore force $m=0$, so $\C$ is essentially
binary. Lemma~\ref{binary} gives the bound $B=22$ and uniqueness
at equality. For $q=4$, $\LL$ uses all four symbols in its first
coordinate and has $4\cdot5=20$ words, proving sharpness.

\subsection*{Longer lengths}
View $\C$ as a five-symbol code. For $n\ge9$,
Theorem~\ref{main} gives both the bound $B$ and uniqueness.
At $n=8$ the five-symbol maximum is $30$, attained only by
$\LL$. Since that code uses five symbols in one position,
$|\C|\le29=B$.

To prove uniqueness at $29$, we return to the bounds in the
proof of Theorem~\ref{main} with $q=5$ and $n=8$. If no two
words are at distance four, Lemma~\ref{local}(3) gives
$|\C|\le8$. With at most five active coordinates we have
$|\C|\le25$.

Suppose more than five coordinates are active and some pair
is at distance four. If every triple has $v\le5$, the bounds
$4q+s$ and $4q+3$ in Section~\ref{small} are at most $24$.
In the common-pair case each of the at most six groups uses at
most four symbols per position, giving $|\C|\le2+6\cdot4=26$
by Lemma~\ref{local}(2).

Thus a code of size $29$ must contain a triple with $v=6$.
After the relabeling of Section~\ref{six}, either all weights
are at most two or the code is essentially binary, since otherwise
\eqref{sixbound} would give $|\C|\le24$. In the first case
Lemma~\ref{local}(1) gives $\B$ up to equivalence, and in the
second Lemma~\ref{binary} gives the same conclusion.
Equivalence descends to the original alphabet because the
relabeling of the letters actually used extends to a permutation
in each position. This proves Theorem~\ref{other}.

\subsection*{Equality at length six}
The uniqueness result for $n\ge7$ cannot be extended to length
six. Among even binary words of length six, only
complementary pairs are at distance six. A maximum binary code
containing zero thus chooses zero and one word from each of the
other fifteen pairs. Every choice works. Choosing the word with
first bit zero in each pair gives a constant coordinate, whereas
$\B$ has none.

Over four symbols the partition used in the proof of the bound
again requires us to choose one word from each coset. Here the
choices in different cosets must also be compatible. We describe
all such choices, allowing repetitions up to equivalence. Translate a
codeword to zero. The plane $W$ from Lemma~\ref{full} projects
bijectively onto each coordinate. Independent changes of basis
therefore turn $W$ into the plane of constant words
$\bar a=(a,a,a,a,a,a)$, $a\in\mathbb F_2^2$.

Take any six-dimensional subspace $D$ containing $W$ with
$Q|_D=0$. Each of the sixteen cosets of $W$ in $D$ has a unique
representative with first entry zero. For the coset $w+W$ this
is $w+\overline{w_1}$. Writing $R=\{u\in D:u_1=0\}$ for the set
of representatives, we obtain precisely the maximum codes in this form
\[
     \{u+\overline{f(u)}:u\in R\},
     \qquad f:R\longrightarrow\mathbb F_2^2,\quad f(0)=0,
\]
where for every distinct $u,v\in R$,
\[
             f(u)+f(v)\in\{u_i+v_i:1\le i\le6\}.
\]
The value $f(u)$ specifies which constant word to add to the
representative $u$, and $f(0)=0$ selects zero. The condition on
$f(u)+f(v)$ says exactly that the two chosen words agree somewhere.
This excludes the only forbidden positive even distance. Keeping
the codes that use at most three symbols in each coordinate gives
the case $q=3$ after relabeling.

\subsection*{Use of artificial intelligence}
OpenAI's ChatGPT assisted in developing and checking the mathematical
arguments, reviewing the literature and preparing the manuscript.
The author is responsible for the proofs and references.

\end{document}